\documentclass{amsart}
\usepackage{amssymb,latexsym,amsmath,amsthm, graphicx, epsfig}

\newtheorem{theorem}{Theorem}
\newtheorem{corollary}{Corollary}
\newtheorem{lemma}{Lemma}

\begin{document}

\title[Multisets of partitions]{Multisets of partitions, or, double partitions}
\author{William J. Keith} \address{Department of Mathematical Sciences\\ Michigan Tech\\ Houghton, MI  49931-1295}
\email{wjkeith@mtu.edu}

\begin{abstract}
Multipartitions, which are ordered sequences of partitions, are fundamental objects of study in partition theory.  The closely related unordered objects, multisets of partitions, have received little consideration to date, but an initial exploration suggests a great wealth of results of all types are available.  In this article we prove many such results of a wide variety, illustrating a large field beyond for investigators.  Theorems include combinatorial equivalences, connections with mex functions, implied identities on the multiplicities of parts in partitions, and congruences with notably nontrivial aspects to the analysis.
\end{abstract}

\maketitle

\section{Introduction}

The object of this paper is to consider multisets of partitions, the sum of whose weights is $n$, with particular interest to those in which the number of elements in the sequence is specified.    Without this specification, these objects have received some study; their generating function and number was apparently first calculated by Sylvester \cite{Sylvester}, with a followup by Cayley \cite{Cayley1}, who sited the study in terms of the forms of matrices.  Schneider \cite{Schneider} considers multisets of partitions, though in a completely different direction, creating an algebra from the multisets.  Kaneiwa \cite{Kaneiwa} gave the asymptotics of the sequence with no entries the empty partition, and named them \emph{double partitions}, considering them as partitions with each part (a \emph{rough part}) assigned a partition of the given size (a \emph{fine part}).

Kaneiwa's formulation prevents any component of the sequence from being empty.  Once we specify a length of interest, however, the combinatorially cleaner description argues for a more general view.  We will simply consider these as unordered sequences, or multisets, of partitions.  As a representative we will frequently give the list of components in lexicographic order.  In particular, we will, unless otherwise specified, allow the empty partition as a component.

Hence $\{ (2), (1,1,1) \}$ is a double partition of 5.  It has two rough parts, 2 and 3, with 2 and 1 appearing as fine parts.  The list of all double partitions of 3 with no component the empty partition is $$\{ (3) \}, \{ (2,1) \}, \{ (1,1,1) \}, \{ (2), (1) \}, \{ (1,1), (1) \}, \{ (1), (1), (1) \}.$$  The list of double partitions of 3 with exactly 2 components, the empty partition allowed, is $$\{ (3), \emptyset \}, \{ (2,1), \emptyset \}, \{ (1,1,1), \emptyset \}, \{ (2), (1) \}, \{ (1,1), (1) \}.$$

Equivalent to disallowing the empty partition is to consider double partitions of $n$ as being an infinite, lexicographically ordered sequence of partitions with weights summing to $n$, necessitating that only finitely many are nonempty.

Requiring components to not be the empty partition, but allowing lengths to vary, the generating function of the number $pd(n)$ of double partitions of $n$ is $$\sum_{n=0}^\infty pd(n) q^n = \prod_{i=1}^\infty \frac{1}{(1-q^i)^{p(i)}}$$ in which $p(i)$ is the number of ordinary partitions of $i$. The coefficients $pd(n)$ are sequence A001970 of the Online Encyclopedia of Integer Sequences. If the components are to be distinct and nonempty, the generating function is $$\sum_{n=0}^\infty pdd_{\neq \varnothing}(n) q^n = \prod_{i=1}^\infty (1+q^i)^{p(i)}$$ and the coefficients $pdd_{\neq \varnothing}(n)$ are sequence A261049 of the OEIS.

Our goal in this paper is primarily to consider double partitions under the requirement that the number of components, some of which may be the empty partition, is fixed to be some whole number $t$.  Our most immediate motivation comes from a recent paper of Bacher and de la Harpe (\cite{BdlH}, Proposition 11), in which the following theorem is established concerning what they called the \emph{conjugacy growth} of the infinitary symmetric group (permutations on $\mathbb{N}$ with a finite number of non-fixed points), and its alternating subgroup (the subgroup generated by the 3-cycle permutations $(i,i+1,i+2)$).

\begin{theorem}\label{BacherDLHarpe} Let $a(n)$ be the number of conjugacy classes in the finitary alternating group for which the minimum word length of any factorization of any member of the class, in the generators $(i,i+1,i+2)$, is $n$.  Then $$\sum_{n=0}^\infty a(n) q^n = \frac{1}{2} \left( \frac{1}{(q;q)_\infty^2} + \frac{1}{(q^2;q^2)_\infty} \right).$$
\end{theorem}

To a partition theorist, this immediately suggests a different interpretation.

\begin{lemma} The numbers $a(n)$ also count the number of 2-element multisets $\{\alpha, \beta\}$ of partitions with total weight $\vert \alpha \vert + \vert \beta \vert = n$.
\end{lemma}

This can be seen by direct examination: the first summand of the theorem yields ordered pairs of partitions, half of the count of which yields a single representative of the class $\{(\alpha, \beta), (\beta,\alpha)\}$ when $\alpha \neq \beta$, and half the number of pairs $(\alpha, \alpha)$, to which the second summand adds another half.

It seems like a natural generalization to consider a different number of components in unordered $t$-tuples of partitions, and this is the aim of this paper.  This restriction does not seem to have received direct attention - the sequences involved seem to appear but once in the literature, as a subtable of a later paper of Cayley (\cite{Cayley2}, p. 441, ``Subsidiary Table, GF column 4, second factor''),  on the counting of trees for chemical structures, and were later unremarked upon save for a student thesis checking its numbers \cite{Bos}.

We find that these objects possess a striking number of combinatorial features: congruences, symmetries, and connections to other partition classes.  There appears to be a great deal of unplumbed combinatorial interest in this class of partition structures.  In the following sections we give some results sampling the apparent multitude of available theorems.

Our first class of results includes generating functions for double partitions under various restrictions.  Throughout the paper, we denote by $f_j$ the most common version of the Pochhammer symbol that we will need: \begin{align*}(a;q)_n &= \prod_{k=0}^{n-1} (1-a q^k) \\ (a;q)_\infty &= \prod_{k=0}^\infty (1-aq^k) \\ f_j &:= \prod_{k=1}^\infty (1-q^{jk}) = (q^j;q^j)_\infty.\end{align*}

Let $\lambda = (1^{m_1}, 2^{m_2}, 3^{m_3}, \dots)$ be a partition of $t$, for which we write $\lambda \vdash t$, having $m_1$ 1s, $m_2$ 2s, and so forth.  Denote by $c_\lambda$ the number of permutations of $t$ which have $\lambda$ as their cycle structure, which is known (see \cite{HararyPalmer}, eq. (2.2.4)) to be $$c_\lambda = \frac{t!}{1^{m_1(\lambda)} m_1(\lambda)! 2^{m_2(\lambda)} m_2(\lambda)! \dots }.$$

Our first theorems are the generating functions counting double partitions of $n$ with exactly $t$ components under various restrictions.  Unless otherwise specified, components may be the empty partition.

\begin{theorem}\label{genfn} The generating function for double partitions with $t$ components is $$\sum_{n=0}^\infty up_t(n) q^n = \frac{1}{t!}  \sum_{\lambda \vdash t} c_\lambda \prod_{j=1}^\infty f_j^{-m_j(\lambda)} .$$
\end{theorem}

The first few examples of these are the following.

\begin{align*}
\sum_{n-0}^\infty up_1(n) q^n &= \sum_{n=0}^\infty p(n) q^n = \frac{1}{f_1} \\
\sum_{n=0}^\infty up_2(n) q^n &= \frac{1}{2} \left( \frac{1}{f_1^2} + \frac{1}{f_2} \right) \\
\sum_{n=0}^\infty up_3(n) q^n &= \frac{1}{6} \left( \frac{1}{f_1^3} + \frac{3}{f_2 f_1} + \frac{2}{f_3} \right) \\
\sum_{n=0}^\infty up_4(n) q^n &= \frac{1}{24} \left( \frac{1}{f_1^4} + \frac{6}{f_1^2 f_2} + \frac{3}{f_2^2} + \frac{8}{f_3 f_1} + \frac{6}{f_4} \right) \\
&\dots .
\end{align*}

Theorem \ref{genfn} yields the asymptotics of the $t$-component double partitions as an immediate corollary.

\begin{corollary}\label{asymps} The number of double partitions of $n$ with $t$ components grows asymptotically as $1/t!$ times the number of $t$-multipartitions of $n$, given by Murty \cite{Murty}: $$up_t(n) \sim \frac{1}{t!} \left( \frac{t}{24} \right)^{\frac{t+1}{4}} \frac{\text{exp}\left( \frac{2\pi}{\sqrt{6}} \sqrt{nt} \right)}{\sqrt{2} n^{\frac{t+3}{4}}} .$$
\end{corollary}

Simple combinatorial argument yields from Theorem \ref{genfn} the generating function for double partitions of $n$ with $t$ components, none of which is allowed to be empty: 

\begin{theorem}\label{nonempty} The generating function for the number of double partitions of $n$ with $t$ components, none of which is the the empty partition, is $$\sum_{n=0}^\infty q^n (up_t(n) - up_{t-1}(n)),$$ both terms of which can expand as above.
\end{theorem}

The coefficients of this function appear as the columns of OEIS sequence A061260.

\begin{theorem}\label{gfdist} The generating function for the number of $t$-component double partitions of $n$, wherein all components are distinct, is $$\sum_{n=0}^\infty up_{t,<2}(n) q^n = \frac{1}{t!}  \sum_{\lambda \vdash t} c_\lambda (-1)^{M_2(\lambda)} \prod_{j=1}^\infty f_j^{-m_j(\lambda)}$$ where $M_2(\lambda)$ is the number of even parts in $\lambda$.
\end{theorem}

Early examples are: 

\begin{align*}
\sum_{n=0}^\infty up_{3,<2}(n) q^n &= \frac{1}{6} \left( \frac{1}{f_1^3} - \frac{3}{f_2 f_1} + \frac{2}{f_3} \right) \\
\sum_{n=0}^\infty up_{4,<2}(n) q^n &= \frac{1}{24} \left( \frac{1}{f_1^4} - \frac{6}{f_1^2 f_2} + \frac{3}{f_2^2} + \frac{8}{f_3 f_1} - \frac{6}{f_4} \right) \\
&\dots .
\end{align*}

Last in this direction, the general loosening of the restriction on the number of appearances of a partition yields the following generating function, of which Theorem \ref{gfdist} is a special case.

\begin{theorem}\label{gfrdist} The generating function for the number of $t$-component double partitions of $n$, wherein no partition appears as a component $r$ or more times, is $$\sum_{n=0}^\infty up_{t,<r}(n) q^n = \frac{1}{t!}  \sum_{\lambda \vdash t} c_\lambda (1-r)^{M_r(\lambda)} \prod_{j=1}^\infty f_j^{-m_j(\lambda)}$$ wher $M_r(\lambda)$ is the number of parts in $\lambda$ divisible by $r$.
\end{theorem}

An example of this theorem is the following generating function, for 4-component double partitions, with no part repeated 3 or more times:

$$\sum_{n=0}^\infty up_{4,<3}(n) q^n = \frac{1}{24} \left( \frac{1}{f_1^4} + \frac{6}{f_1^2 f_2} + \frac{3}{f_2^2} - \frac{16}{f_1 f_3} + \frac{6}{f_4} \right) .$$

In addition to these theorems we include generating functions for many variations of the basic conditions on the component partitions.  Inclusion of all of these theorems would make this introduction very long, so we refer the interested reader to Section \ref{genfnlists}.

In Section \ref{combresults}, we consider the combinatorics of these partitions, especially in comparison to typical theorems for ordinary partitions.

The easiest basic observation is simply that we may apply any combinatorial mapping to components individually.

\begin{lemma}\label{equalcomponents} If the number of partitions of $n$ satisfying Condition $A$ is equal to the number of partitions of $n$ satisfying Condition $B$, then the number of double partitions of $n$ of $t$ components, in which components satisfy Condition $A$ individually, is equal to the number of double partitions of $n$ of $t$ components, in which components satisfy Condition $B$ individually.
\end{lemma}

So, for instance, given the famous theorem of Euler and later Sylvester on partitions into distinct and odd parts (later, parts not repeating $m$ times and parts not divisible by $m$), the number of double partitions of $n$ with $t$ components, in which all of the components are partitions with distinct parts, equals the number of double partitions of $n$ with $t$ components in which all of the components are partitions with odd parts.

We also consider the component partitions of a double partition having the repetition restriction, yielding the following theorem.

\begin{theorem}\label{franklincomponents} The number of double partitions of $n$ in which the components are nonempty, and repeat less than $m$ times, equals the number of double partitions of $n$ in which each component partition has at least one part not divisible by $m$.
\end{theorem}

We prove this both analytically and combinatorially.

We note that the $m=2$ case of this theorem is itself a special case of a generalization of Euler's odd-distinct theorem in a different direction, toward compositions, by Naranjo and Ram\'{i}rez (\cite{NarRam}, Theorem 5).  Certainly all of the analysis in this paper would apply, with modest effort, to sets of compositions.

In contrast, if we demand that the rough parts themselves are distinct or odd, the number of associated double partitions is \emph{not} equal; we discuss the computational result in the last section.

We make a connection between unordered pairs of partitions and Baruah et al.'s $\sigma_o mex(n)$ and $\sigma_e mex(n)$ statistics from \cite{BaruahEtAl}.  Define $$\sigma_o mex(n) = \sum_{{\lambda \vdash n} \atop {2 \nmid mex(\lambda)}} mex(n),$$ the sum of the mex statistic (the \emph{minimal excludant}, the smallest positive integer not appearing as a part in a partition) over all partitions of $n$ in which the mex is odd, and likewise $\sigma_e mex(n)$ the sum where the mex is even.  We have the following identity as an easy corollary of their generating functions for $\sigma_o mex(n)$ and $\sigma_e mex(n)$.

\begin{theorem}\label{MexStat} The following identities of $q$-series hold: 
\begin{align*} \sum_{n=0}^\infty \sigma_o mex(n)q^n - \frac{1}{2} ( (-q;q)_\infty^2 +  (-q^2; q^2)_\infty ) &=  - \sum_{k=1}^\infty (-q^2;q^2)_{k-1} q^k (q^{k+1};q)_\infty^2 \\ \sum_{n=0}^\infty \sigma_e mex(n) q^n -  \frac{1}{2} ( (-q;q)^2 - (-q^2; q^2)_\infty  ) &= \sum_{k=1}^\infty (-q^2;q^2)_{k-1} q^k (q^{k+1};q)_\infty^2.
\end{align*}
\end{theorem}

These identities have the following combinatorial interpretations.

\begin{corollary}\label{MexCor}For any $n$, $\sigma_o mex(n)$ minus the number of unordered pairs of partitions into distinct parts totaling $n$ equals the number of partitions of $n$ with the following conditions: 
\begin{enumerate} \item parts appear in 2 possible colors; \item parts are distinct though colors can distinguish equal part sizes; 
\item there is a smallest part appearing exactly once, and this part does so in the first color;
\item partitions are counted with a sign weight given by the parity of the number of part sizes appearing exactly once.
\end{enumerate}

For any $n$, $\sigma_e mex(n)$ minus the number of unordered pairs of distinct partitions into distinct parts totaling $n$ equals $(-1)$ times the number of partitions of $n$ satisfying the conditions above.
\end{corollary}

For example, $\sigma_o mex(6)$ considers the partitions of 6.  Of these, those with odd minimal excludant are $\{6, 42, 33, 222\}$ with mex 1, and $\{2211, 21111\}$ with mex 3, for $\sigma_o mex(6) = 4 \cdot 1 + 2 \cdot 3 = 10$.  

The 12 unordered pairs of partitions of 6 into distinct parts are \begin{multline*} \{6, \varnothing\}, \{ 51, \varnothing \},  \{ 42 , \varnothing \},  \{ 321 , \varnothing \},  \{ 5 , 1 \} , \{ 41, 1 \}, \\  \{ 32, 1 \} ,  \{ 4 , 2 \},  \{ 31, 2 \},  \{3 , 3\},  \{ 3 , 21 \},  \{ 21 , 21\} .\end{multline*}  

The difference between these cardinalities is $-2$. The partitions 6 of the third type in the first clause are 

\begin{align*}
6_1, \, 5_11_1, \, 5_2 1_1, \, 4_1 2_1, \, 4_2 2_1, \, 4_1 1_2 1_1,\,  3_12_11_1, \, 3_22_11_1, \, 3_12_21_1, \, 3_22_21_1.
\end{align*}

Of these, 6 have an odd number of parts, and 4 have an even number of parts, for a sign-weighted count of $4 - 6 = -2$.

Another class of results consists of identities concerning polynomial combinations of the frequencies of part sizes in partitions, which arise from the combinatorial equality of some of the aforementioned sets.  

\begin{theorem}\label{m1mults} $$\sum_{t=0}^\infty \sum_{\lambda \vdash t} (-1)^{t - \ell(\lambda)} \frac{1}{\prod_{j=1}^\infty j^{m_j(\lambda)}m_j(\lambda)!} m_1(\lambda) = 2.$$
\end{theorem}

\begin{theorem}\label{m2mults} $$\sum_{t=0}^\infty \sum_{\lambda \vdash t} (-1)^{t - \ell(\lambda)} \frac{1}{\prod_{j=1}^\infty j^{m_j(\lambda)}m_j(\lambda)!} \left(m_2(\lambda) + m_1(\lambda) + \binom{m_1(\lambda)+1}{2} \right) = 4.$$
\end{theorem}

Here $\ell(\lambda)$ is the length of $\lambda$, its number of parts, and it is easy to see that for $\lambda \vdash t$, the quantities $t - \ell(\lambda)$ and $M_2(\lambda)$ are of the same parity.

We extend these identities further into their more general statement connected with the D'Arcais polynomials.

Our final collection of results in Section \ref{congsection} is a series of congruences satisfied by these functions.  The proofs of these congruences have interest beyond the usual proofs of congruences for eta-quotients since they arise because they require analysis for a collection of related eta-quotients regarding the same congruence simultaneously.  The apparently more common style of result requires that all of the summand quotients satisfy the congruence, and the first examples we show are of this type.

\begin{theorem}\label{up2mod2a}
For $n \geq 0$, $k \in \{3, 6, 8, 9, 10 \}$, it holds that $$up_2(242n+22k+1) \equiv 0 \pmod{2}.$$
\end{theorem}

\begin{theorem}\label{up3mod3power}
For fixed $k \in \mathbb{N}$, let $\delta_k = (7 \times 9^k+1)/8 \equiv 8^{-1} \pmod{9^k}$.  Then for all integers $n \geq 0$, it holds that $$up_3(9^k n + \delta_k) \equiv 0 \pmod{3^{2k+1}}.$$
\end{theorem}

Not following from the above theorem, it also holds by simpler argument that 

\begin{theorem}\label{up3for3mod2} $$up_3(3n+2) \equiv 0 \pmod{3}.$$\end{theorem}

Other congruences possess the even more striking feature that the congruence arises not from each term of the sum individually, but by cancellation among them.  As the author was proving the list of congruences for this paper, his doctoral student Philip Cuthbertson observed that the following congruence is of this type.

\begin{theorem}\label{up4mod2}
For $n \geq 0$, it holds that $$up_4(4n+3) \equiv 0 \pmod{2}.$$
\end{theorem}

In the last section we close with some remarks and some of the many open questions about double partitions.


\section{Generating Functions}\label{genfnlists}

\subsection{Proof of Theorem \ref{genfn}}

The proof is by P\'{o}lya counting.  The number of unordered $t$-tuples of partitions of total weight $n$ is equal to the number of orbits of the symmetric group acting on ordered $t$-tuples of partitions of weights totaling $n$.  

The weight $n_i$ which a given partition contributes to an unordered $t$-tuple of partitions has $p(n_i)$ different possible ways it could arise; thus the weight generating function of P\'{o}lya colors is the partition function $1/f_1$.  Hence the P\'{o}lya enumeration theorem (\cite{HararyPalmer}, p. 42, equation (2.4.6)) says that the weight generating function of unordered $t$-tuples is $$F_t(q) = Z_G(1/f_1, 1/f_2, \dots, 1/f_t)$$ where $$Z_G(t_1, t_2, \dots, t_n) = \frac{1}{\vert S_n \vert} \sum_{\rho \in S_n} t_1^{c_1(\rho)} \dots t_n^{c_n(\rho)}$$ is the cycle index polynomial for the symmetric group.  This is the claim of the theorem, and the coefficients in this cycle polynomial are the numbers given. They appear in the Online Encyclopedia of Integer Sequences \cite{OEIS} as sequence A036039.

\hfill $\Box$

We also note that the generating functions so obtained are the coefficients of $x^t$ in the two-variable generating function $$\prod_{k=0}^\infty \frac{1}{(1- x q^k)^{p(k)}}.$$  It is in this form that they arise in the afore-mentioned table in Cayley \cite{Cayley2}.

\subsection{Proof of Corollary \ref{asymps}}

The growth of the generating function is clearly dominated by the term $1/f_1^t$.  All other terms are of lower orders of growth, and the whole generating function is simply a linear combination of these with rational coefficients.

\hfill $\Box$

\subsection{Proof of Theorem \ref{nonempty}} To any double partition of $t-1$ components we may append an empty partition to yield a double partition of $t$ components.  The partitions that are not so obtained are precisely the $t$-component double partitions of $n$ with no empty partition as a component. \hfill $\Box$

\phantom{.}

We also note that the generating functions so obtained are the coefficients of $x^t$ in the two-variable generating function $$\prod_{k=1}^\infty \frac{1}{(1- x q^k)^{p(k)}}.$$

\subsection{Proof of Theorem \ref{gfdist}} A less-commonly used property of P\'{o}lya enumeration is that the number of orbits of the symmetric group acting on ordered $t$-tuples of objects with counting function $W(q)$, in which elements of the tuples are required to be distinct, is $$Z_G(t_1, -t_2, t_3, -t_4, \dots, (-1)^{1-n} t_n).$$  See (\cite{HararyPalmer}, Corollary (2.2.6) and identity (2.6.1)). Evaluated using the partition function $1/f_1$ as the weight function, we obtain the claim. \hfill $\Box$

We also note that the generating functions so obtained are the coefficients of $x^t$ in the two-variable generating function $$\prod_{k=0}^\infty (1+ x q^k)^{p(k)}.$$

\subsection{Proof of Theorem \ref{gfrdist}} Finally in this line, the same argument that normally yields the specialization above for P\'{o}lya enumeration with distinct parts generalizes to the restriction to parts appearing not more than $r$ times.  It has appeared in the literature of power-sum symmetric functions (Armstrong, Proposition 5.1 \cite{Armstrong} cites a proposition and remark of Doty and Walker \cite{DotyWalker}), and the author thanks Max Alexseyev of the Seqfan mailing list for the pointer \cite{Alexseyev}. \hfill $\Box$

\phantom{.}

All of these theorems are proved by direct application of the P\'{o}lya enumeration theorem, and the argument would equally well apply to double partitions in which the components are 

\begin{enumerate}
\item restricted to satisfy any condition, for which the weight generating function is known, and 
\item required to appear at most $r$ times, with $r$ possibly infinite.
\end{enumerate}

\noindent We simply evaluate Theorem \ref{genfn}, \ref{gfdist}, or \ref{gfrdist} with the arguments being $F(q)$ where $F(q)$ is the appropriate generating function.  For instance, the generating function for partitions with distinct parts is $(-q;q)_\infty$, and so we have the following example.

\begin{theorem}\label{gfdistparts} The generating function for double partitions of $n$ with $t$ components, all of which are partitions into distinct parts, is $$\frac{1}{t!}  \sum_{\lambda \vdash t} c_\lambda \prod_{j=1}^\infty (-q^j;q^j)_\infty^{m_j(\lambda)}.$$
\end{theorem}

The generating function for partitions into odd parts is the same as that for distinct parts, although it can also be written as $\frac{1}{(q;q^2)_\infty}$.  Hence we have the following theorem.

\begin{theorem}\label{gfoddparts} The generating function for double partitions of $n$ with $t$ components, all of which are partitions into odd parts, is $$\frac{1}{t!}  \sum_{\lambda \vdash t} c_\lambda \prod_{j=1}^\infty (q^j;q^{2j})_\infty^{-m_j(\lambda)}.$$
\end{theorem}

If $F(q) = \sum_{n=0}^\infty a(n) q^n$, then the generating functions so obtained are the coefficients of $x^t$ in the two-variable generating function $$\prod_{k=0}^\infty \frac{1}{(1 - x q^k)^{a(k)}}.$$

In comparison to Theorem \ref{nonempty}, if we insist that we desire components to be both distinct and nonempty, we cannot simply append an empty partition to those with $t-1$ components.  Now we can give a recursive form.  Let $upne_{t,<2}(n)$ be the number of $t$-component double partitions of $n$ in which components must be distinct and no component is the empty partition.

\begin{theorem}\label{distnonempt} We have $A_1(q) := \sum_{n=0}^\infty upne_{1,<2}(n) q^n = \frac{1}{f_1} - 1$, and for $t \geq 2$, \begin{multline*}A_t(q) := \sum_{n=0}^\infty upne_{t,<2}(n) q^n = \sum_{n=0}^\infty up_{t,<2}(n) q^n - \sum_{n=0}^\infty upne_{t-1,<2}(n) q^n \\
 = \sum_{i=0}^t (-1)^i up_{t-i,<2}(n) q^n .
 \end{multline*}
\end{theorem}

\subsection{Proof of Theorem \ref{distnonempt}} We have for $n \geq 1$ that $upne_{1,<2}(n) = p(n)$ and for $n=0$ that $upne_{1,<2}(0) = 0$, which yields the $t=1$ claim.  This is also $\sum_{n=0}^\infty q^n ( up_1(n) - up_0(n))$.

For $t \geq 2$, begin with double partitions of $t$ components required to be distinct, enumerated in Theorem \ref{gfdist}.  Now observe that to a partition with $t-1$ distinct, nonempty components, we may append an empty partition and gain a double partition of $t$ distinct components.  The partitions not obtained in this way are those with distinct, nonempty components.  

Invoking the recurrence down to the base case $t=1$, we obtain the final claim of the theorem.

An alternative proof which offers different insight may be obtained from noting that $A_t(q)$ is the coefficient of $x^t$ in the generating function $$\prod_{k=1}^\infty (1+x q^k)^{p(k)},$$ which is exactly $$\frac{\prod_{k=0}^\infty (1 + x q^k)^{p(k)}}{1+x} = \left( \prod_{k=0}^\infty (1+x q^k)^{p(k)} \right) (1 - x + x^2 - x^3 + \dots ),$$ and the numerator is the two-variable generating function wherein the coefficient of $x^t$ gives, as remarked before, the generating series counting double partitions of $t$ components with distinct, not necessarily nonempty parts.

  \hfill $\Box$
  
Finally we remark that the generating function of Theorem \ref{distnonempt} can be obtained applying P\'{o}lya to the weight generating function $\frac{1}{f_1} - 1$.

Other generating functions, where conditions are set other than repetition number on components relating to one another, require further tools.  For instance, we have the following, which for the second part requires the colored version of P\'{o}lya.

\begin{theorem}\label{gfdistroughparts} The generating function for the number of double partitions of $n$ in which the rough parts are distinct is $$\sum_{n=0}^\infty pdp(n) q^n = \prod_{k=0}^\infty (1+ p(k) q^k).$$ The generating functions for the number $pdp_t(n) q^n$ of double partitions of $n$ with exactly $t$ components in which the rough parts are distinct, for small $t$, are as follows.  \begin{align*} \sum_{n=0}^\infty pdp_1(n) q^n &= \frac{1}{f_1} \\
\sum_{n=0}^\infty pdp_2(n) q^n &= \sum_{n=0}^\infty \sum_{k=0}^{\lceil{n/2} \rceil - 1} p(n-k) p(k) q^n = \frac{1}{2} \left( \frac{1}{f_1}^2 - \sum_{n=0}^\infty p(n)^2 q^{2n} \right) \\
\sum_{n=0}^\infty pdp_3(n) q^n &= \frac{1}{6} \left( \frac{1}{f_1^3} - 3 \frac{1}{f_1} \left( \sum_{n=0}^\infty p(n)^2 q^{2n} \right) + 2 \sum_{n=0}^\infty p(n)^3 q^{3n} \right) \\
& \dots 
\end{align*}
\end{theorem}

\subsection{Proof of Theorem \ref{gfdistroughparts}} The first claim is direct from the definition.  For the generating functions with $t$ components, we invoke the colored version of the P\'{o}lya enumeration theorem; the logic is otherwise similar.

\hfill $\Box$

Noting that the original definition of $pdp(n)$ introduces a factor of 2 because the empty partition may or may not be included, we may instead consider $pdp^\prime(n)$ to be $(1/2)pdp(n)$, and disallow the empty partition as a component.  The coefficients $pdp^\prime(n)$ are then in the OEIS at sequence number A271619.

If we desire that rough parts be odd, we have the following.

\begin{theorem}\label{gfoddprougharts} The generating function for double partitions of $n$ where the rough parts are all odd is $$\sum_{n=0}^\infty ppo(n) q^n = \prod_{k=1}^\infty (1-q^{2k-1})^{-p(2k-1)}.$$
\end{theorem}

The claim is immediate by logic similar to the foregoing theorems.  We could replace odd parts by any subset of $\mathbb{N}$ and their associated partition numbers for exponents.

If we desire to restrict the number of components for double partitions with rough parts odd, then we may apply P\'{o}lya to the generating function for partitions of odd numbers, which is itself the generating function $$PO(q) := \sum_{k=1}^\infty p(2k-1) q^{2k-1} = \frac{1}{2} \left( \frac{1}{f_1} - \frac{1}{(-q;-q)_\infty} \right) = \frac{1}{2} \left( \frac{1}{f_1} - \frac{f_1 f_4}{f_2^3}  \right).$$

The technique generalizes indefinitely.
  
\section{Combinatorial results}\label{combresults}

In the previous section we showed several generating functions, among them for double partitions with components being partitions into distinct parts, components being distinct partitions, and rough parts being themselves distinct, along with double partitions in which components were partitions into odd parts, and rough parts themselves being odd.

We observed in passing that if two sets of partitions of $n$ satisfying different conditions are known to be equal, then the number of double partitions with components satisfying those conditions are equal.  The proof is immediate.

\subsection{Proof of Lemma \ref{equalcomponents}} Since the two sets of partitions will have the same generating function, apply the P\'{o}lya counting argument to each set and the same counting function will result.  Combinatorially, if a bijection between the two sets is known, simply apply the bijection to components individually.  This will preserve the number of components.  \hfill $\Box$

Hence for instance, the generating functions of Theorems \ref{gfdistparts} and \ref{gfoddparts} are equal, for any given $t$ or in the limit.

\begin{theorem}\label{odddistcomp} The following holds as an identity of $q$-series: $$\frac{1}{t!}  \sum_{\lambda \vdash t} c_\lambda \prod_{j=1}^\infty (-q^j;q^j)_\infty^{m_j(\lambda)} = \frac{1}{t!}  \sum_{\lambda \vdash t} c_\lambda \prod_{j=1}^\infty (q^j;q^{2j})_\infty^{-m_j(\lambda)}.$$
\end{theorem}

This follows from the first identity in partition theory, Euler's proof that the number of partitions into distinct parts equals the number of partitions into odd parts.  Our next few theorems consider other generalizations and adaptations of this identity.

We now note that while partitions may be distinct from one another, there is not a well-established notion of oddness for partitions, other than their size.  Hence if we are to look for an analogue of Euler's identity for double partitions in which components must be distinct -- and, to ignore the inconvenient factor of 2, nonempty -- we might ask whether there exists a class of double partitions in which components that are elements of the class may appear with unrestricted frequency.  It is a simple task to fit, one by one, exponents to the identity $$\prod_{k=1}^\infty (1+q^k)^{p(k)} = \prod_{k=1}^\infty \frac{1}{(1-q^k)^{a_k}},$$ and the result of the experiment yields Theorem \ref{franklincomponents}.

\subsection{Proof of Theorem \ref{franklincomponents}}  If $n$ is odd, all of its partitions have at least one odd part.  If $n$ is even, the partitions of $n$ which entirely consist of even parts are in bijection with partitions of $n/2$ by dividing each part by 2.  Hence the generating function for double partitions in which each component partition has at least one odd part is $$\frac{1}{\prod_{k=1}^\infty (1-q^{2k-1})^{p(2k-1)} (1-q^{2k})^{p(2k) - p(k)}} = \frac{ \prod_{j=1}^\infty (1-q^{2j})^{ p(j)}}{\prod_{k=1}^\infty (1-q^{k})^{p(k)}} = \prod_{j=1}^\infty (1+q^j)^{p(j)}$$ and the last term is the generating function for double partitions wherein components must be distinct partitions.

This easily generalizes to the case of modulus $m$: partitions of $n$ either have a part not divisible by $m$, or are in bijection with partitions of $n/m$ by dividing each part by $m$, and this yields the following.

\begin{multline*}\left( \frac{1}{\prod_{m \nmid k} (1-q^{k})^{p(k)}} \right) \prod_{j=1}^\infty \frac{1}{(1-q^{mj})^{p(mj) - p(j)}} \\ = \frac{\prod_{j=1}^\infty (1-q^{mj})^{p(j)}}{\prod_{k=1}^\infty (1-q^{k})^{p(k)}} = \prod_{j=1}^\infty (1+q^j + \dots + q^{(m-1)j})^{p(j)}
\end{multline*}

\noindent and the last term is the generating function for double partitions in which any given partition can only appear less than $m$ times.

\hfill $\Box$


Readers familiar with the proof of Euler's theorem in $q$-series will immediately recognize the usual generating function transformation and its adaptations to other moduli.  Firstly, it comes with the same basic combinatorial proof: in any sequence of distinct partitions, replace any partition with only even parts by two copies of the partition with each part size halved, and repeat this until all components have at least one odd part.  The process is reversible.

To generalize, we may replace $p(k)$ by any exponent sequence $g(k)$, and $2k$ by $mk$ for any $m > 1$, so long as $g(mk) \geq g(k)$ for all $k \geq 1$.

\begin{theorem}\label{franklinG} Suppose that the number of partitions of $k$ satisfying Condition $A$ is $g(k)$.  Then the number of double partitions of $n$ into components repeating less than $m$ times, each satisfying Condition $A$, equals the number of double partitions of $n$ wherein the component partitions of rough parts not divisible by $m$ satisfy Condition $A$, and component partitions of rough parts $mk$ appear in a number of colors equal to $g(mk) - g(k)$.
\end{theorem}

Theorem \ref{franklincomponents} has Condition $A$ as ``any nonempty partition''; then the formulation ``has at least one part not divisible by $m$'' is a further interpretation of $g(mk) - g(k)$.

\subsection{Proof of Theorem \ref{MexStat}} Baruah \emph{et al.} \cite{BaruahEtAl} establish the following generating function identities: 

\begin{align*} \sum_{n=0}^\infty \sigma_o mex(n)q^n &= \frac{1}{2} ( (-q;q)_\infty^2 + (q;q)_\infty^2 ) \\ \sum_{n=0}^\infty \sigma_e mex(n) q^n &= \frac{1}{2} ( (-q;q)^2 - (q;q)_\infty^2 ) .
\end{align*}

This looks strikingly similar to the generating function for unordered pairs of partitions which are each into distinct parts, and so we manipulate the series to consider the difference.  We employ the identity $$(q;q)_\infty^2 = (-q^2; q^2)_\infty - 2 \sum_{k=1}^\infty (-q^2;q^2)_{k-1} q^k (q^{k+1};q)_\infty^2.$$

The left-hand side is easily seen to be describing partitions in which parts may appear in two different ``colors,'' with partitions weighted by the parity of the number of parts appearing.  On the right-hand side, the first term generates such partitions in which parts always appear in both colors if at all, which necessarily are counted with positive weight.  The second term describes partitions in which at least one part appears exactly once: $k$ indexes the smallest such part in the partition, which may appear in either of the two possible colors.

Inserting this identity into Baruah \emph{et al.}'s identities, we obtain

\begin{align*} \sum_{n=0}^\infty \sigma_o mex(n)q^n - \frac{1}{2} ( (-q;q)_\infty^2 +  (-q^2; q^2)_\infty ) &=  - \sum_{k=1}^\infty (-q^2;q^2)_{k-1} q^k (q^{k+1};q)_\infty^2 \\ \sum_{n=0}^\infty \sigma_e mex(n) q^n -  \frac{1}{2} ( (-q;q)^2 - (-q^2; q^2)_\infty  ) &= \sum_{k=1}^\infty (-q^2;q^2)_{k-1} q^k (q^{k+1};q)_\infty^2,
\end{align*}

as claimed.  

\subsection{Proofs of Theorems \ref{m1mults} and \ref{m2mults}}

Because the terms of the P\'{o}lya expansions involve the multiplicities of parts in the partitions involved, the $q$-series identities implied by Lemma \ref{equalcomponents} and similar equalities yield infinite classes of combinatorial statements about the multiplicities of partitions.

If we ask for the generating function for double partitions with distinct components, without regard to the number of parts, then we note that we can also write this as $$\sum_{n=0}^\infty ppd(n) q^n = 2(1+q)(1+q^2)^2(1+q^3)^3(1+q^4)^5\dots = 2 \prod_{k=1}^\infty (1+q^k)^{p(k)}.$$

But we could also add the generating functions refined by number of components:

$$\sum_{n=0}^\infty ppd(n)q^n = \sum_{t=0}^\infty \frac{1}{t!} \sum_{\lambda \vdash t} (-1)^{t - \ell(\lambda)} \frac{t!}{\prod_{j=1}^\infty j^{m_j(\lambda)}m_j(\lambda)! f_j^{m_j(\lambda)}}.$$

And so the coefficients of any $q^n$ in these two series must be equal.  The series begins $$\sum_{n=0}^\infty ppd(n) q^n = 2 + 2q + 4 q^2 + 10 q^3 + 18q^4 + \dots .$$

To prove Theorem \ref{m1mults}, we now observe that the coefficient of $q^1$ in $\frac{1}{\prod_{j=1}^\infty f_j^{m_j(\lambda)}}$ is $m_1(\lambda)$.

Hence $$\sum_{t=0}^\infty \sum_{\lambda \vdash t} (-1)^{t - \ell(\lambda)} \frac{1}{\prod_{j=1}^\infty j^{m_j(\lambda)}m_j(\lambda)!} m_1(\lambda) = 2,$$ as claimed.

Likewise, for any given $\lambda$, the coefficient of $q^2$ in $\frac{1}{\prod_{j=1}^\infty f_j^{m_j(\lambda)}}$ is $$m_2(\lambda) + m_1(\lambda) + \binom{m_1(\lambda)+1}{2}.$$

Hence $$\sum_{t=0}^\infty \sum_{\lambda \vdash t} (-1)^{t - \ell(\lambda)} \frac{1}{\prod_{j=1}^\infty j^{m_j(\lambda)}m_j(\lambda)!} \left(m_2(\lambda) + m_1(\lambda) + \binom{m_1(\lambda)+1}{2} \right) = 4,$$ as claimed.  \hfill $\Box$

We can proceed down the list to obtain an infinite class of identities.  For an indeterminate power $k$, expand powers of $1/f_1$ as follows.

\begin{align*} \frac{1}{f_1^k} &= 1 + k q + \left( k + \binom{k+1}{2} q^2 \right) q^2 + \left( k + k^2 + \binom{k+2}{3} \right) q^3 + \dots \\
&= \sum_{w=0}^\infty q^w \left( \sum_{{\rho \vdash w} \atop {\rho = 1^{r_1} 2^{r_2} \dots}} \prod \binom{k+r_i+1}{r_i} \right) \\ &=: \sum_{w=0}^\infty D_w(k) q^w.
\end{align*}

These $D_w(k)$ are the \emph{D'Arcais polynomials}.

For any $\lambda = 1^{m_1} 2^{m_2} \dots$, let $$F_n (\lambda) = \sum_{{\mu \vdash n} \atop {\mu = 1^{s_1} 2^{s_2} \dots }} \prod_{i=1}^n D_{s_i} (m_i) .$$

Hence we have 

\begin{align*} F_1(\lambda) &= D_1(m_1) = m_1(\lambda) \\
F_2(\lambda) &= D_1(m_2) + D_2 (m_1) \\ &= m_2(\lambda) + m_1(\lambda) + \binom{m_1(\lambda)+1}{2} \\
F_3(\lambda) &= D_1 (m_3) + D_1 (m_2) D_1 (m_1) + D_3 (m_1) \\ &= m_3(\lambda) + m_2(\lambda) m_1(\lambda) + \binom{m_1(\lambda) + 2}{3} \\
F_4(\lambda) &= D_1(m_4) + D_1(m_3) D_1(m_1) + D_2(m_2) + D_1(m_2) D_2(m_1) + D_4(m_1) \\
&= m_4 + m_3 m_1 + \left( m_2 + \binom{m_2+1}{2} \right) + m_2 \left( m_1 + \binom{m_1+1}{2} \right) \\ &\quad + m_1 + m_1^2 + \binom{m_1 +1}{2} + m_1 \binom{m_1+1}{2} + \binom{m_1+3}{4} \\
 & \dots .
\end{align*}

Then from the previous discussion, we have the following theorem.

\begin{theorem}\label{alllengths} $$pdd(n) = \sum_{t=0}^\infty \sum_{\lambda \vdash t} (-1)^{t-\ell(\lambda)} \frac{1}{\prod_{j=1}^t j^{m_j(\lambda)} m_j(\lambda)!} F_n(\lambda) .$$
\end{theorem}

Of course, it is also the case that the coefficient $up_{t,<2}(n)$ is 0 if there are no double partitions of $n$ with $t$ distinct components, and so these summands are nonzero for only finitely many, initial $t$ in any given such identity.

Define the sequence $a(n)$ by listing $p(i)$ copies of the nonnegative integer $i$, and summing the first $n+1$ entries: 

\begin{center}\begin{tabular}{c|c|c|c|c|c|c|c|c|c|c|c|c|c|c}
 i & 0 & 1 & 2 & 2 & 3 & 3 & 3 & 4 & 4 & 4 & 4 & 4 & 5 & \dots \\
\hline a(n) & 0 & 1 & 3 & 5 & 8 & 11 & 14 & 18 & 22 & 26 & 30 & 34 & 39 & \dots 
\end{tabular}\end{center}

\begin{theorem} If $t > a(n)$, then $$\sum_{\lambda \vdash t} (-1)^{t-\ell(\lambda)} \frac{1}{\prod_{j=1}^t j^{m_j(\lambda)} m_j(\lambda)!} F_n(\lambda) = 0.$$
\end{theorem} 

Examples of this theorem are that the nonzero contributions for Theorem \ref{m2mults}, for $n=2$, come only from $t=1$ and $t=2$, and for $n=4$, only from $t=1$, $t=2$, and $t=3$, since the minimum size of a double partition with 4 distinct components is $a(4) = 0 + 1 + 2 + 2 = 5$.

\section{Congruences}\label{congsection}

When we state of two series $A(q) := \sum_{n=n_0}^\infty a(n) q^n$ and $B(q) := \sum_{n=n_1}^\infty b(n) q^n$ that $A(q) \equiv_m B(q)$ we mean that $a(n) \equiv b(n) \pmod{m}$ for all $n \in \mathbb{Z}$.

In our congruence proofs we will find the following fact repeatedly useful: by the Binomial Theorem, it is easily seen that for all primes $p$ and positive powers $j > 0$, $$f_t^{p^j} \equiv f_{pt}^{p^{j-1}} \pmod{p^j}.$$  In particular, $f_1^2 \equiv_2 f_2$, and $f_1^4 \equiv_4 f_2^2$.

We will use a number of theorems from the theory of modular forms to identify holomorphic modular forms and calculate their \emph{weight}, \emph{level}, \emph{character}, and \emph{Sturm bound}, for use in verifying congruences.  The theorems used are standard and are not otherwise crucial to the paper, and so we refer readers to either the standard texts (e.g. \cite{Koblitz} or \cite{WebMod}), or to Section 3.1 of a previous paper of the current author's and a collaborator \cite{KZ}, where the immediately relevant tools are collected.  

\subsection{Proof of Theorem \ref{up2mod2a}} 

We begin by noting that since $1/f_2$ only has nonzero coefficients on terms $q^{2j}$ of even power, it is immediate that for all integer $n$, $$up_2(2n+1) = \frac{1}{2} p_2(2n+1).$$  The 2-dissection of $1/f_1^2$ is well-known (see e.g. \cite{XiaYao}, equation (2.15)): $$\frac{1}{f_1^2} = \frac{f_8^5}{f_2^5 f_{16}^2} + 2q \frac{f_4^2f_{16}^2}{f_2^5 f_8}.$$  Hence $$\sum_{n=0}^\infty up_2 (2n+1) q^n = \sum_{n=0}^\infty \frac{1}{2} p_2(2n+1) q^n = \frac{f_2^2 f_8^2}{f_1^5 f_4} \equiv_2 f_1^{11}.$$  

Let $f_1^{11} =: \sum_{n=0}^\infty a(n) q^n$.  The theorem would now be a consequence of the following lemma.

\begin{lemma}\label{feleven} $$\sum_{n=0}^\infty a(11n) q^n \equiv_2 f_1 + q^5 f_{11}^{11}.$$
\end{lemma}

The theorem would follow because $f_1$ has nonzero coefficients only at the pentagonal numbers, which never have residue 3, 6, 8, 9, or 10 modulo 11, and the coefficients of $q^5 f_{11}^{11}$ are of course nonzero only at $q^n$ when $n \equiv 5 \pmod{11}$.

\begin{proof}[Proof of the lemma] We construct three auxiliary functions: $$\alpha = \eta(484z)^{12} \eta(121z)^2 \eta(z)^{22} \, , \, \beta = \eta(242z)^{16} \eta(121z)^{18} \eta(11z)^2 \, , \, \gamma = \eta(484z)^{12} \eta(121z)^{24} .$$

We calculate that each of these functions are holomorphic modular forms of level $N = 968$ (or any multiple thereof), weight $k = 18$, and character $\chi(d) = \left( \frac{484}{d} \right)$, which is the principal character modulo 22.  Hence their sum $\alpha + \beta + \gamma$ is a form in $M_{18}(\Gamma_0(968), \chi)$ as well, and therefore so is $(\alpha + \beta + \gamma) \vert U(11)$.

We now observe that $$\alpha + \beta + \gamma \equiv_2 \left( \eta(121z)^{50} \right) \left( q^{22/24} \right) \left( f_2^{11} + f_{22} + q^{110} f_{242}^{11} \right).$$

Hence $$(\alpha + \beta + \gamma) \mid U(11) \equiv_2 \left( q^{23} f_{11}^{50} \right) \left( \sum_{n=0}^\infty a(11n) q^{2n} - f_2 - q^{10} f_{22}^{11} \right) .$$

The Sturm bound for $M_{18}(\Gamma_0(968),\chi)$ is 2376.  Using the Mathematica computer algebra package we wish to check that the coefficients of $$\sum_{n=0}^\infty a(11n) q^{2n} - f_2 - q^{10} f_{22}^{11} $$ are all even up to the coefficient on the term $q^{2376}$.  This calculation was run on a laptop computer and the property was found to hold.  Hence it must be the case that all coefficients of $(\alpha + \beta + \gamma) \vert U(11)$ are even up to this bound as well, and thus by Sturm's theorem all coefficients of the form are even.

Since $f_{11}^{50}$ is nonzero modulo 2, we can divide through the congruence by this factor.  Noting also that $q^{23}$ is not a zero-divisor in $\mathbb{Z}_2[[q]]$, it must follow that all coefficients of $\sum_{n=0}^\infty a(11n) q^{2n} - f_2 - q^{10} f_{22}^{11}$ are even.  Making the substitution $q^2 \rightarrow q$, we find that the claimed congruence of power series holds.

\end{proof}

\subsection{Proof of Theorem \ref{up3mod3power}}

The generating function for $up_3(n)$ is $$\sum_{n=0}^\infty up_3(n) q^n = \frac{1}{6} \left( \frac{1}{f_1^3} + 3 \frac{1}{f_1 f_2} + 2 \frac{1}{f_3} \right).$$  Since the coefficients of $\frac{1}{f_3}$ are always 0 in any of the progressions of concern to the theorem, we attend to the other two terms.

In \cite{Chan}, Chan considers $$\sum_{n=0}^\infty a(n) q^n = \frac{1}{f_1f_2}$$ and establishes (Theorem 1) that $$a(3^kn + c_k) \equiv 0 \pmod{3^{k+\alpha}}$$ where $c_k$ is the inverse for 8 modulo $3^k$, and $\alpha = 1$ if $k$ is even or 0 if $k$ is odd.  Hence $3 \frac{1}{f_1 f_2}$ contributes an amount divisible by $3^{2k+2}$ to $up_3(9^kn+\delta_k)$, as $\delta_k = c_{2k}$.

For the term $\frac{1}{f_1^3}$, we turn to Hirschhorn \cite{Hirschhorn}, who shows (identity (1.5)) that for $k \geq 1$, $$p_3 (9^{k}n + \delta) \equiv 0 \pmod{9^{k+1}}.$$

Since both terms possess divisibilities that exceed the required power of 3 by at least 1, the division by 6 results in a quotient with the required power of 3 (the two terms are congruent modulo 2 since $f_1^2 \equiv f_2 \pmod{2}$), and the theorem is proved.

\hfill $\Box$

\subsection{Proof of Theorem \ref{up3for3mod2}}

Again, the term $\frac{1}{f_3}$ does not contribute a nonzero coefficient to any term $q^{3n+2}$.  

Chan's theorem yields that $\frac{3}{f_1 f_2}$ yields a contribution divisible by 9 in the progression $3n+2$.

Now write $$\frac{1}{f_1^3} = \frac{f_1^6}{f_1^9} \equiv_3 \frac{f_1^6}{f_3^3}.$$ It suffices to show that $f_1^6$ contributes a term divisible by 9 in the progression $3n+2$.

Consider the well-known expansion $$f_1^3 = \sum_{n=0}^\infty (-1)^n (2n+1) q^{\binom{n+1}{2}}.$$  The triangular numbers are all 0 or 1 modulo 3, so in $f_1^6$, the square of this function, the only terms $q^{3n+2}$ that occur must arise from the product of two powers $\binom{n+1}{2}$ of residue 1 modulo 3.  But these occur exactly when $n \equiv 1 \pmod{3}$, in which case the coefficient in $f_1^3$ is $(-1)^n (2(3k+1) +1) \equiv 0 \pmod{3}$.  Hence the product of two such terms is divisible by 9, and it follows that the coefficient of any $q^{3n+2}$ in $\frac{1}{3} \frac{1}{f_1^3}$ is divisible by 3.  (We know $f_1^3$ and $f_1 f_2$ are congruent modulo 2, as must have held to obtain an integer value after division by 6.)

\hfill $\Box$

\subsection{Proof of Theorem \ref{up4mod2}}

The generating function for $up_4(n)$ is $$\sum_{n=0}^\infty up_4(n) q^n = \frac{1}{24} \left( \frac{1}{f_1^4} + \frac{6}{f_2 f_1^2} + \frac{3}{f_2^2} + \frac{8}{f_3 f_1} + \frac{6}{f_4} \right).$$

Clearly, $\frac{6}{f_4}$ and $\frac{3}{f_2^2}$ contribute 0 to the progression $up_4(4n+3)$.

From \cite{XiaYao} we have (equations 3.1 and 3.2) that $$\frac{8}{f_3 f_1} = 8 \sum_{n=0}^\infty p_{1,3} (n) q^n = 8 \left( \frac{f_8^2 f_{12}^5}{f_2^2 f_4 f_6^4 f_{24}^2} + q \frac{f_4^5 f_{24}^2}{f_2^4 f_6^2 f_8^2 f_{12}} \right).$$ Hence $$\sum_{n=0}^\infty p_{1,3} (2n+1) q^n = \frac{f_2^5 f_{12}^2}{f_1^4 f_3^2 f_4^2 f_6}.$$  By $f_1^2 \equiv_2 f_2$, this becomes $$ 8 \sum_{n=0}^\infty p_{1,3}(2n+1) q^n \equiv_{16} \frac{f_2 f_{12}}{f_4},$$ which contributes coefficients divisible by 16 to the sum inside the parentheses for $up_4(4n+3)$.  

It remains to consider $\frac{1}{f_1^4}$ and $\frac{6}{f_2 f_1^2}$.  Again by \cite{XiaYao}, equation (2.7), we have  $$\sum_{n=0}^\infty p_4(4n+3) \equiv_{16} 8 \frac{f_2^6 f_4^{19}}{f_1^{23} f_8^6} \equiv_{16} 8 f_1^{17}.$$

By equation (2.15) of \cite{XiaYao}, we have  $$\frac{1}{f_1^2} = \frac{f_8^5}{f_2^5 f_{16}} + 2q \frac{f_4^2 f_{16}^2}{f_2^5 f_8}.$$  Hence $$\frac{6}{f_1^2}{f_2} = 6 \left( \frac{f_8^5}{f_2^6f_{16}^2} + 2q \frac{f_4^2f_{16}^2}{f_2^6f_8} \right).$$  Thus \begin{align*}6 \sum_{n=0}^\infty p_{1,1,2}(2n+1) q^n &\equiv_{16} 12 \frac{f_2^2 f_8^2}{f_1^6 f_4} \equiv_{16} 12 \frac{f_2^2 f_4^3}{f_1^6} \equiv_{16} \frac{f_4^3}{f_1^2} \\ &\equiv_{16} 12 f_4^3 \left( \frac{f_8^5}{f_2^5 f_{16}} + 2q \frac{f_4^2 f_{16}^2}{f_2^5 f_8} \right).
\end{align*}

Thus finally,

$$6\sum_{n=0}^\infty p_{1,1,2}(4n+3) q^n \equiv_{16} 24 \frac{f_2^5 f_8^2}{f_1^5 f_4} \equiv_{16} 8 f_1^{17}.$$

Hence $\frac{1}{f_1^4}$ and $\frac{6}{f_1^2 f_2}$ contribute either 0 or 8 modulo 16, and always the same amount modulo 16.  Thus their sum is always an even amount when divided by the factor of 8 in 24.  Furthermore, these contributions are indeed sometimes nonzero modulo 16.

The residues modulo 3 of the individual terms being not relevant to the congruence modulo 2 (consider arithmetic in $\mathbb{Z}_2$ to see this), we conclude that the claimed congruence holds.

\hfill $\Box$

\section{Remarks and open questions}

The results in this article are clearly but the tip of the iceberg.

Several results of the congruence section appeared because those congruences, with any additional powers of the modulus necessary to cancel out factors in $1/t!$, were satisfied by each of the component terms of the generating function for some unordered $t$-tuples of partitions.  These terms are all of the form $$\frac{c_\lambda}{f_1^{m_1} f_2^{m_2} \dots f_t^{m_t}}$$ for some partition $\lambda = 1^{m_1} 2^{m_2} \dots t^{m_t}$ of $t$.  The frequency with which this happens suggests that it might be of interest to inquire about whether an analytic statement can be made concerning the likelihood of such congruences appearing for general $t$.

While we saw that it is possible for a congruence to arise for an overall function $up_t(n)$ despite individual terms not satisfying the congruence, in general this seems like it would be a more difficult proposition to arrange.  For instance, for the function $$\sum_{n=0}^\infty up_2(n) q^n = \frac{1}{2} \left( \frac{1}{f_1^2} + \frac{1}{f_2} \right),$$ such a congruence would require that $\frac{1}{f_1^2}$ and $\frac{1}{f_2}$ consistently have values in some arithmetic progression which are nonzero but the negative of each other modulo some $m$.  Can a statement be made about the relative frequency or rarity of such congruences compared to those of the type above?

The combinatorial theorems such as Theorem \ref{MexStat} seem like bijective proofs (or, more likely, 1-to-mex proofs) would be of great interest.  Other combinatorial results similar to classical partition theory, which equate classes of double partitions satisfying different conditions, should be obtainable and seem like they would involve new insights onto partitions.

For ordinary partitions of $n$, Euler's theorem states that those with distinct parts are equinumerous with those having only odd parts.  The equality does not hold at the level of rough parts.  Computationally, we observe that the number of double partitions of $n$ with rough parts distinct is greater than the number with rough parts odd up until $n = 1126$, whereupon the sign of the difference changes.  Whether it does so again for much larger value(s) of $n$, we do not venture to conjecture, and we leave this as an open problem for interested investigators.

Considering the result of Bacher and de la Harpe, we may note that the conjugacy growth series of the symmetric group itself is $1/f_1 = \sum_{n=0}^\infty up_1(n) q^n$, and ask: are there natural groups with conjugacy growth series equal to $\sum_{n=0}^\infty up_3(n) q^n$, $up_4(n)$, and so forth?

It is not difficult to see that any linear combination of eta-quotients $$\frac{a}{f_1^{a_1}f_2^{a_2} \dots} + \frac{b}{f_1^{b_1} f_2^{b_2} \dots } + \dots$$ can be written uniquely in the ring generated by the functions $\sum_{n=0}^\infty up_t(n) q^n$, just as they can be written as combinations of the multipartition functions.  (The coefficients on each term in $\sum_{n=0}^\infty up_t(n) q^n$ are nonzero and positive; order partitions by refinement and the variables appropriately; the resulting linear equations are triangular and thus uniquely solvable.)  In particular, the multipartition functions $1/f_1^k$ can be so written.  The multipartition functions are fundamental to much of partition analysis and combinatorics; here, their relationship to the double partition functions is similar to the relationship between the power-sum and the complete homogeneous symmetric functions, or the Schur symmetric functions.  It is perhaps not too much of a conceptual reach to consider that these generating functions for $t$-component partition multisets might play an equally fundamental role in the analysis of partitions and their related $q$-series in the future.

\subsection{Declarations} No generative AI was used at any point in the preparation of this paper.


\end{document}